\documentclass[12pt]{article}

\usepackage[T1]{fontenc}
\usepackage{amsmath,amssymb,amsthm,mathtools}
\usepackage[margin=1in]{geometry}
\usepackage{enumitem}
\usepackage{hyperref}
\usepackage{nicefrac}

\newtheorem{theorem}{Theorem}[section]

\newtheorem{claim}[theorem]{Claim}
\newtheorem{notation}[theorem]{Notation}
\newtheorem{proposition}[theorem]{Proposition}
\newtheorem{corollary}[theorem]{Corollary}
\theoremstyle{definition}

\theoremstyle{remark}
\newtheorem{remark}[theorem]{Remark}

\newcommand{\Free}{\mathop{\ast}}

\title{Density of Vertex-Transitive Graphs in the Homomorphism Order}

\author{
Muhammad Abu Radi\thanks{This research was conducted while
the first author was a doctoral student at the Hebrew
University of Jerusalem. Email: \texttt{aburadi.muhammad@gmail.com}}\\
Independent Researcher
\and
Micha A. Perles\\
Einstein Institute of Mathematics\\
The Hebrew University of Jerusalem, Jerusalem, Israel
}

\begin{document}

\maketitle
\begin{abstract}
We show that if $G$ and $H$ are finite graphs, $H$ is vertex-transitive, $K_2\to G\to H$, and $H\nrightarrow G$, then there exists a finite vertex-transitive graph $K$ strictly between $G$ and $H$ in the homomorphism order. The special case where $G$ is also vertex-transitive was proved by Tardif~\cite{FractionalMultiples}. A key ingredient in the proof is a construction of an infinite vertex-transitive extension of a finite graph.
\end{abstract}

\section{Introduction}
All graphs in this paper are undirected and simple (no loops, no multiple edges).
A \textit{graph} \(G\) is an ordered pair \(G=(V,E)\), where \(V=V(G)\) is the set of \textit{vertices} and \(E=E(G)\) is the set of \textit{edges} of \(G\). Each edge is an unordered pair of (distinct) vertices. \(o(G)=|V(G)|\) is the \textit{order} of \(G\) and \(e(G)=|E(G)|\) is the \textit{size} of \(G\). The \textit{valence} \(val_{G}(v)\) of a vertex \(v\) is the cardinality of the set of edges containing \(v\). If $G$ is finite, that is, $o(G)<\infty$, then
\[
\sum_{v\in V(G)}val_G(v)=2e(G).
\]

\subsection{Homomorphisms}

A \textit{homomorphism} from a graph \(G\) to a graph \(H\) is a vertex map \(\varphi:V(G)\rightarrow V(H)\) that satisfies: for all \(a,b\in V(G)\), \(\{a,b\}\in E(G)\) implies \(\{\varphi(a),\varphi(b)\}\in E(H)\). (Equivalently, for any independent set of vertices \(S\subseteq V(H)\), the preimage \(\varphi^{-1}(S)\) is independent in \(G\).)

\begin{notation}
If there is a homomorphism \(\varphi:V(G)\rightarrow V(H)\), we write \(G\rightarrow H\). If there is no such homomorphism, we write \(G\nrightarrow H\). If both \(G\rightarrow H\) and \(H\rightarrow G\), we write \(G\leftrightarrow H\). If \(G\rightarrow H\) but \(H\nrightarrow G\), we write \(G\rightarrowtail H\). 
\end{notation}

The composition \(\psi\circ\varphi\) of two homomorphisms \(\varphi:V(G)\rightarrow V(H)\) and \(\psi:V(H)\rightarrow V(K)\) is a homomorphism from \(G\) to \(K\). It follows that the relation "\(\rightarrow\)" is transitive (and reflexive) on the class of (finite) graphs, and the relation "\(\leftrightarrow\)" is an equivalence relation on that class. The relation "\(\rightarrow\)" on graphs induces a partial order relation on the collection of homomorphic equivalence classes (also denoted by "\(\rightarrow\)").

A vertex map \(\varphi:V(G)\rightarrow V(H)\) is an \textit{isomorphism} if \(\varphi\) is bijective and satisfies \(\{a,b\}\in E(G)\) iff \(\{\varphi(a),\varphi(b)\}\in E(H)\). A homomorphism \(\varphi:V(G)\rightarrow V(G)\) is an \textit{endomorphism} of \(G\), and an isomorphism \(\varphi:V(G)\rightarrow V(G)\) is an \textit{automorphism} of \(G\). The automorphisms of \(G\) form a group (under composition), denoted by \textit{Aut}(\(G\)). \(G\) is \textit{vertex-transitive} if \textit{Aut}(\(G\)) acts transitively on \(V(G)\).

A finite graph $M$ is called a \textit{core} if there is no
homomorphism from $M$ to a proper subgraph of $M$. A graph $M$ is a core of $G$ if $M$ is a core and $M\leftrightarrow G$. The following proposition collects basic properties of cores.

\begin{proposition}
Let $G$ be a finite graph.
\begin{enumerate}
    \item Every finite graph has a core.
    \item A finite graph is a core if and only if every endomorphism
    of it is an automorphism.
   \item If $M_1$ and $M_2$ are cores of $G$, then they are isomorphic. Thus, every finite graph has a unique core up to isomorphism.
    \item The core of $G$ is isomorphic to an induced subgraph of $G$.  
    \item If $G$ is vertex-transitive, then its core is
    vertex-transitive as well \cite{Welzl1984}.
\end{enumerate}
\end{proposition}

\begin{corollary}
\label{Core Connected}
The core of a finite vertex-transitive graph is connected.
\end{corollary}

Denote by $K_{n}$ ($n$ is a nonnegative integer) the complete graph of order $n$ ($0\leq n<\infty$). Note that a homomorphism $\varphi:G\rightarrow K_{n}$ is just an (admissible) $n$-coloring of $V(G)$. Thus, for a finite graph $G$, $$\chi(G)=\textnormal{min}\{n\in\mathbb{N}\mid G\rightarrow K_{n}\}.$$

The \textit{direct product} $G\times H$ is defined as follows: $V(G\times H)=V(G)\times V(H)$,  and $(g,h)$ and $(g^{\prime},h^{\prime})$ are adjacent (in $G\times H$) iff  $\{g,g^{\prime}\}\in E(G)$ and $\{h,h^{\prime}\}\in E(H)$. Note that the projections $\pi_{1}:G\times H\rightarrow G$ ($\pi_{1}(g,h)=g$) and $\pi_{2}:G\times H\rightarrow H$ ($\pi_{2}(g,h)=h$) are homomorphisms, and any two homomorphisms $\varphi:K\rightarrow G$ and $\psi:K\rightarrow H$ can be combined to a homomorphism $\varphi\times\psi:K\rightarrow G\times H$, such that $\pi_{1}\circ(\varphi\times\psi)=\varphi$ and $\pi_{2}\circ(\varphi\times\psi)=\psi$.

Let $\Gamma$ be a group with unit element $e_{\Gamma}$, and let $S$ be a subset of $\Gamma\backslash\{e_{\Gamma}\}$, $S=S^{-1}$. The (undirected) \textit{Cayley graph} $Cay(\Gamma,S)$ is the graph with vertex-set $\Gamma$, with two vertices $g,h$ adjacent iff $g^{-1}h\in S$. Cayley graphs are vertex-transitive (Consider left multiplication by elements of $\Gamma$.). Moreover, every nonempty vertex-transitive graph $G$ is homomorphically equivalent to a Cayley graph (see \cite[p.~118]{StructureAndSymmetry}).\\ 
The direct product of two Cayley graphs $Cay(\Gamma_{1},S_{1})$ and $Cay(\Gamma_{2},S_{2})$ is again a Cayley graph (Consider the group $\Gamma_{1}\times\Gamma_{2}$ and the set $S=S_{1}\times S_{2}$.).

\subsection{The Main Result}

Given finite graphs $G$ and $H$, $G\rightarrowtail H$, we may look for a graph $K$ that lies strictly between them, i.e. $G\rightarrowtail K\rightarrowtail H$. Such a graph $K$ always exists, unless $G=K_{0}$ and $H\leftrightarrow K_{1}$, or $G\leftrightarrow K_{1}$ and $H\leftrightarrow K_{2}$.

\begin{theorem}[Welzl~\cite{ColorFamilies}]
\label{E.Welzl}
Let $G$ and $H$ be finite graphs such that $G\rightarrowtail H$.
Then there exists a finite graph $K$ such that
$G\rightarrowtail K\rightarrowtail H$, except when
$G=K_0$ and $H\leftrightarrow K_1$, or
$G\leftrightarrow K_1$ and $H\leftrightarrow K_2$.
\end{theorem}

A short proof of Theorem~\ref{E.Welzl} in the case
$K_2\to G$ can be found in \cite[p.~144]{StructureAndSymmetry}.

Under the hypotheses of Theorem~\ref{E.Welzl}, if $K_2\to G$
and both $G$ and $H$ are vertex-transitive, then $K$ can be
chosen to be vertex-transitive. This was proved by
Tardif~\cite{FractionalMultiples}.

In this paper, we prove the following:

\begin{theorem}
\label{our density theorem}
Let $G$ and $H$ be finite graphs such that $K_{2}\rightarrow G\rightarrowtail H$ and $H$ is vertex-transitive. Then there exists a finite vertex-transitive graph $K$ such that $G\rightarrowtail K\rightarrowtail H$. 
\end{theorem}

\subsubsection{Residually Finite Groups} 

A group $\Gamma$ is \textit{residually finite} (RF) if for every element $x\in\Gamma\backslash\{e_{\Gamma}\}$, $\Gamma$ has a normal subgroup $N_{x}$ of finite index that misses $x$. Equivalently, for every such $x$ there is a homomorphism $\varphi:\Gamma\rightarrow F$ ($F$ finite) such that $\varphi(x)\neq e_{F}$. (This extends from elements $x\in\Gamma\backslash\{e_{\Gamma}\}$ to finite sets $X\subseteq\Gamma\backslash\{e_{\Gamma}\}.)$  We shall use the fact that the free product of finitely many finite groups is residually finite \cite[Proposition 22]{Cohen1989}.


\section{Proof of the Main Theorem}
\subsection{Preliminaries}
Let $G$ and $H$ be finite graphs such that $K_{2}\rightarrow G\rightarrowtail H$ and $H$ is vertex-transitive. We wish to show that there exists a finite, vertex-transitive graph $K$ that lies strictly (homomorphically) between $G$ and $H$, i.e. $G\rightarrowtail K\rightarrowtail H$. By Theorem \ref{E.Welzl}, choose a finite graph $G^{\prime}$ such that $G\rightarrowtail G^{\prime}\rightarrowtail H$. If there exists a finite vertex-transitive graph $K$ such that $G^{\prime}\rightarrow K\rightarrowtail H$, then $G\rightarrowtail K\rightarrowtail H$, since $K\rightarrow G$ would imply $G^{\prime}\rightarrow G$. Thus, it suffices to show that whenever finite graphs $G$ and $H$ satisfy $K_{2}\rightarrow G\rightarrowtail H$ and $H$ is vertex-transitive, there exists a finite vertex-transitive graph $K$ such that $G\rightarrow K\rightarrowtail H$. As noted earlier, every nonempty vertex-transitive graph is homomorphically equivalent to a Cayley graph. Thus, we may assume that $H$ is a Cayley graph of a finite group. Let $n\geq\max\{|V(G)|,\chi(H)\}$. Fix a homomorphism $\varphi:G\to H$ and an injection
$c:V(G)\to V(K_n)$. Then the map $f:V(G)\to V(H\times K_n)$ given by
$f(x)=(\varphi(x),c(x))$ is an injective homomorphism, so $G$ is
isomorphic to a subgraph of $H\times K_n$. Since $H\times K_n$ is a Cayley graph homomorphically
equivalent to $H$, and adding isolated vertices to the nonempty graph
$G$ preserves its homomorphism class, we may assume that $G$ is a
spanning subgraph of $H\times K_n$. It therefore suffices to prove the following theorem:

\begin{theorem}
\label{Our Specific density theorem}
 Let $H$ be a finite Cayley graph, and suppose that $G$ is a spanning subgraph of $H$ such that $K_{2}\rightarrow G\rightarrowtail H$. Then there exists a finite vertex-transitive graph $K$ such that $G\rightarrow K\rightarrowtail H$.    
\end{theorem}

We shall prove Theorem \ref{Our Specific density theorem} in two stages. First, we construct an infinite vertex-transitive graph $\widetilde{G}$ such that $G\rightarrow\widetilde{G}\rightarrow H$. In the second stage, using residual finiteness, we construct a finite vertex-transitive graph $K$ such that $G\rightarrow K\rightarrowtail H$.

\subsection{Stage I: The Construction of
\texorpdfstring{$\widetilde{G}$}{G tilde}}

Let $H$ be a finite group and $S$ a subset of $H\backslash\{e_{H}\}$ such that $S^{-1}=S$. Let us denote the Cayley graph $Cay(H,S)$ also by $H$. For every $\alpha\in H$, define an isomorphic copy $H_{\alpha}=\{(\alpha,h)\mid h\in H\}$ of $H$ (the multiplication is given by $(\alpha,h)(\alpha,h^{\prime})=(\alpha,hh^{\prime})$) and a copy $S_{\alpha}=\{(\alpha,s)\mid s\in S\}$ of $S$. Consider the free product of groups $\widetilde{H}:=\Free_{\alpha\in H}H_\alpha$. The identity elements $(\alpha,e_H)$ of the factors are all identified with the identity
$\varepsilon$ of $\widetilde{H}$. Let us denote by $\overset{\sim}{H}$ also the Cayley graph $Cay(\overset{\sim}{H},\overset{\sim}{S})$, where $\overset{\sim}{S}=\bigcup_{\alpha\in H}S_{\alpha}$. Every nonidentity element $\omega\in\widetilde{H}$ has a unique reduced
word representation
\[
\omega=(\alpha_1,h_1)\cdots(\alpha_l,h_l),
\]
where $l\geq 1$, $\alpha_i\in H$ and
$h_i\in H\setminus\{e_H\}$ for $1\leq i\leq l$, and
$\alpha_i\neq\alpha_{i+1}$ for $1\leq i<l$.
The identity element $\varepsilon$ is represented by the empty word,
with $l=0$. The \textit{length} of $\omega$, denoted by $|\omega|$,
is $l$.
For each word $\omega\in\widetilde{H}$, define
$\varphi_\omega:\widetilde{H}\to\widetilde{H}$ by
$\varphi_\omega(\omega')=\omega\omega'$. These maps are graph
automorphisms, and $\varphi_\omega^{-1}=\varphi_{\omega^{-1}}$.

Given $\lambda\in H$, let $\pi_{\lambda}:\widetilde{H}\to
\widetilde{H}$ be defined by $\pi_{\lambda}(\varepsilon)=\varepsilon$
and
\[
\pi_{\lambda}((\alpha_{1},h_{1})\cdots(\alpha_{\ell},h_{\ell}))
=(\alpha_{1}\lambda,h_{1})\cdots(\alpha_{\ell}\lambda,h_{\ell})
\]
for every nonempty reduced word. Clearly, $\pi_{\lambda}$ is
invertible, with inverse $\pi_{\lambda^{-1}}$.
By the universal property of the free product, $\pi_{\lambda}$
is a group homomorphism, since it is obtained by extending
the homomorphisms $H_{\alpha}\to\widetilde{H}$ given by
$(\alpha,h)\mapsto(\alpha\lambda,h)$ ($\alpha\in H$).
Moreover, since $\pi_{\lambda}(\widetilde{S})\subseteq\widetilde{S}$,
$\pi_{\lambda}$ is a graph homomorphism.
The same holds for $\pi_{\lambda^{-1}}$.
Thus, $\pi_{\lambda}$ is both a group automorphism and a graph
automorphism of $\widetilde{H}$.

Finally, let $\rho:\widetilde{H}\to H$ be defined by
$\rho(\varepsilon)=e_H$ and
\[
\rho((\alpha_1,h_1)\cdots(\alpha_\ell,h_\ell))
=h_1\cdots h_\ell
\]
for every nonempty reduced word. By the universal property
of the free product, $\rho$ is a group homomorphism, since
it is obtained by extending the homomorphisms
$H_\alpha\to H$ given by $(\alpha,h)\mapsto h$
($\alpha\in H$). Since $\rho(\widetilde{S})\subseteq S$,
$\rho$ is also a graph homomorphism.

Given $\alpha\in H$ and $\omega\in\overset{\sim}{H}$, denote by $\omega H_{\alpha}$ the subgraph of $\overset{\sim}{H}$ induced by the vertex-set $\{\omega(\alpha,h)\mid h\in H\}$, and observe that $\omega H_{\alpha}$ is an isomorphic copy of $H$ (as a graph). We refer to the subgraphs $\omega H_\alpha$
($\omega\in\widetilde{H}$, $\alpha\in H$) as
\textit{blocks}. Since $\omega(\alpha,e_H)=\omega$ for every $\alpha\in H$,
and since $\omega H_\alpha\cap\omega H_\beta=\{\omega\}$
whenever $\alpha\neq\beta$, the blocks $\omega H_\alpha$
($\alpha\in H$) are distinct and contain $\omega$.
Moreover, any block $uH_\alpha$ containing $\omega$
coincides with $\omega H_\alpha$.
Thus, $\omega$ belongs to exactly $|V(H)|$ blocks. One question that comes to mind is what happens if we delete a vertex $\omega$ from $\widetilde{H}$. We have the following proposition:

\begin{proposition}
\label{vertex deletion proposition}
Every vertex $\omega$ of $\overset{\sim}{H}$ separates the
different blocks $\omega H_{\alpha}$ ($\alpha\in H$).
That is, if $\alpha,\beta\in H$ and $\alpha\neq\beta$,
then every path connecting a vertex of $\omega H_{\alpha}$
to a vertex of $\omega H_{\beta}$ passes through $\omega$.
\end{proposition}

\begin{proof}
Since $\varphi_\omega$ is a graph automorphism of
$\widetilde{H}$, it suffices to show that, for distinct
$\alpha,\beta\in H$, every path connecting a vertex of
$H_\alpha$ to a vertex of $H_\beta$ passes through
$\varepsilon$. 

For each nonempty reduced word $v$, let $\iota(v)$ denote
the index of its first letter. We claim that if $u$ and $v$
are adjacent vertices of $\widetilde{H}\setminus\{\varepsilon\}$,
then $\iota(u)=\iota(v)$. Indeed, $v=u(\gamma,s)$ for some
$(\gamma,s)\in\overset{\sim}{S}$. In reducing $u(\gamma,s)$, at most the last letter of $u$
is affected. Thus, if $|u|\geq 2$, the first letters of
$u$ and $v$ coincide. Suppose that $|u|=1$, say
$u=(\gamma',h)$. If $\gamma'\neq\gamma$, then
$v=(\gamma',h)(\gamma,s)$, and again the first letters
of $u$ and $v$ coincide. Otherwise, $\gamma'=\gamma$
and $v=(\gamma,hs)$, where $hs\neq e_H$ since
$v\neq\varepsilon$. In all cases, $\iota(u)=\iota(v)$.
This proves the claim. Consequently, $\iota$ is constant along every path in
$\widetilde{H}\setminus\{\varepsilon\}$. Since
$\iota(v)=\alpha$ for every $v\in H_\alpha\setminus\{\varepsilon\}$,
the assertion follows.
\end{proof}


Let us now construct the infinite vertex-transitive
extension $\widetilde{G}$ of $G$ as a spanning subgraph
of $\widetilde{H}$. Let $\omega_1,\omega_2$ be adjacent vertices of
$\overset{\sim}{H}$. Then
$\omega_1^{-1}\omega_2=(\beta,s)$ for unique
$\beta\in H$ and $s\in S$. We put
\[
\{\omega_1,\omega_2\}\in E(\overset{\sim}{G})
\quad\Longleftrightarrow\quad
\{\beta\rho(\omega_1),\beta\rho(\omega_2)\}\in E(G).
\]
Since $\omega_2^{-1}\omega_1=(\beta,s^{-1})$,
this definition is independent of the ordering
of the endpoints.

Fix a vertex $\omega\in\overset{\sim}{H}$.
For each $\alpha\in H$, define
\[
\xi_{\alpha}:\omega H_{\alpha}\longrightarrow H
\qquad\text{by}\qquad
\xi_{\alpha}(x)=\alpha\rho(x).
\]
Since
\[
\xi_{\alpha}(\omega(\alpha,h))
=\alpha\rho(\omega)h
\qquad(h\in H),
\]
$\xi_{\alpha}$ is an isomorphism from the block
$\omega H_{\alpha}$ of $\overset{\sim}{H}$ onto $H$.
Since $G$ is a spanning subgraph of $H$, it follows
from the definition of $\widetilde{G}$ that
$\xi_{\alpha}$ is also an isomorphism from
$\widetilde{G}\cap\omega H_{\alpha}$ onto $G$.

Finally, as $\alpha$ ranges over $H$, the images
$\xi_{\alpha}(\omega)=\alpha\rho(\omega)$
range over all the vertices of $G$, each exactly once.

\begin{theorem}
The graph $\widetilde{G}$ is vertex-transitive.
\end{theorem}

\begin{proof}

It suffices to show that for any vertex $\omega\in\overset{\sim}{H}$ there is a graph automorphism $\psi$ of $\overset{\sim}{G}$ such that $\psi(\varepsilon)=\omega$.

Given $\omega\in\widetilde{H}$, let
$\lambda=\rho(\omega)^{-1}$ and put
$\psi=\varphi_\omega\circ\pi_\lambda$.
Clearly, $\psi$ is a graph automorphism of $\widetilde{H}$
mapping $\varepsilon$ to $\omega$. We show that $\psi$
is also a graph automorphism of $\widetilde{G}$.

Observe that, for every $x\in\widetilde{H}$,
\[
\rho(\psi(x))
=\rho(\omega)\rho(\pi_\lambda(x))
=\lambda^{-1}\rho(x).
\]

Let $x,y$ be adjacent vertices of $\widetilde{H}$,
say $x^{-1}y=(\beta,s)$ for some
$(\beta,s)\in\widetilde{S}$. Then
\[
\psi(x)^{-1}\psi(y)
=\pi_\lambda(x^{-1}y)
=(\beta\lambda,s).
\]
Consequently,
\begin{align*}
\{\psi(x),\psi(y)\}\in E(\widetilde{G})
&\iff
\{\beta\lambda\rho(\psi(x)),
  \beta\lambda\rho(\psi(y))\}\in E(G)\\
&\iff
\{\beta\rho(x),\beta\rho(y)\}\in E(G)\\
&\iff
\{x,y\}\in E(\widetilde{G}).
\end{align*}
Thus, $\psi$ is a graph automorphism of $\widetilde{G}$,
as desired.
\end{proof}

Since $\widetilde{G}$ is vertex-transitive, it is regular.
To determine its valence, consider the vertex $\varepsilon$.
The blocks containing $\varepsilon$ are $H_\alpha$
($\alpha\in H$). For each $\alpha\in H$, the isomorphism
$\xi_\alpha$ from $\widetilde{G}\cap H_\alpha$ onto $G$
maps $\varepsilon$ to $\alpha$. Hence,
\[
val(\varepsilon,\widetilde{G}\cap H_\alpha)
=val(\alpha,G).
\]
Since every edge of $\widetilde{G}$ incident with
$\varepsilon$ belongs to exactly one of these blocks,
we obtain
\[
val(\varepsilon,\widetilde{G})
=\sum_{\alpha\in H}
val(\varepsilon,\widetilde{G}\cap H_\alpha)
=\sum_{\alpha\in H}val(\alpha,G)
=2e(G).
\]

\subsection{Stage II: The Construction of \texorpdfstring{$K$}{K}}

We wish to construct a vertex-transitive graph $K$ that satisfies the conditions of Theorem \ref{Our Specific density theorem}, namely:

\begin{enumerate}
    \item $K$ is finite.
    \item $K$ is vertex-transitive.
    \item $G\rightarrow K$.
    \item $K\rightarrow H$.
    \item $H\nrightarrow K$.
\end{enumerate}

Let $H_0$ be a core of $H$, and recall that the core of
a vertex-transitive graph is connected (Corollary
\ref{Core Connected}). Put $d=\operatorname{diam}(H_0)$.

To construct $K$, we first construct a normal subgroup
$N$ of $\widetilde{H}$ of finite index.

Since $\widetilde{H}$ is a free product of finitely many
finite groups, it is residually finite. For each
$\omega\in\widetilde{H}$ such that $0<|\omega|\leq 2d+1$,
let $N_\omega$ be a normal subgroup of $\widetilde{H}$
of finite index such that $\omega\notin N_\omega$.

Put
\[
\widetilde{N}=\ker\rho\cap
\bigcap_{0<|\omega|\leq 2d+1}N_\omega.
\]
Since $H$ is finite, $\ker\rho$ has finite index in
$\widetilde{H}$. Moreover, there are only finitely many
reduced words of length at most $2d+1$. Thus,
$\widetilde{N}$ is a normal subgroup of $\widetilde{H}$
of finite index. Consider the subgroup $$N=\bigcap_{\lambda\in H}\pi_{\lambda}(\overset{\sim}{N})$$ of $\overset{\sim}{H}$. As noted earlier, for all $\lambda\in H$, $\pi_{\lambda}$ is an automorphism of the group $\overset{\sim}{H}$. Thus, for all $\lambda\in H$, $\pi_{\lambda}(\overset{\sim}{N})$ is a normal subgroup of finite index. Since $H$ is finite, we conclude that $N$ is a normal subgroup of $\overset{\sim}{H}$ of finite index. Since $\pi_\lambda$ is bijective and
$\pi_\lambda\circ\pi_\mu=\pi_{\mu\lambda}$, we have,
for every $\lambda\in H$,
\[
\pi_\lambda(N)
=\bigcap_{\mu\in H}\pi_{\mu\lambda}(\widetilde{N})
=\bigcap_{\mu\in H}\pi_\mu(\widetilde{N})
=N.
\] Furthermore, $N\subseteq\overset{\sim}{N}$. Hence, $N$ does not contain words $\omega$ such that $0<|\omega|\leq2d+1$. Denote by $K$ the (finite) quotient group $\nicefrac{\overset{\sim}{H}}{N}$. The elements of $K$ are the cosets $\omega N$ ($\omega\in\overset{\sim}{H}$). We turn $K$ into a graph by defining: $$E(K)=\left\{ \{\omega N,\omega^{\prime}N\}\mid\{\omega,\omega^{\prime}\}\in E(\overset{\sim}{G})\right\}.$$ Note that $K$ has no loops: if $\{\omega,\omega^{\prime}\}\in E(\overset{\sim}{G})$, then $\omega^{\prime}=\omega(\beta,s)$ for some $(\beta,s)\in\overset{\sim}{S}$, hence $\omega^{-1}\omega^{\prime}=(\beta,s)$ and therefore $|\omega^{-1}\omega^{\prime}|=1$. Thus, $\omega^{-1}\omega^{\prime}\notin N$,  namely, $\omega N\neq\omega^{\prime}N$.

\begin{claim}
The graph $K$ is vertex-transitive.
\end{claim}

\begin{proof}
Given $\omega\in\widetilde{H}$, put
$\lambda=\rho(\omega)^{-1}$ and recall that
$\psi=\varphi_\omega\circ\pi_\lambda$ is an automorphism
of $\widetilde{G}$ mapping $\varepsilon$ to $\omega$.

Since $\pi_\lambda(N)=N$, we have
\[
\psi(xN)
=\omega\pi_\lambda(x)\pi_\lambda(N)
=\psi(x)N
\qquad(x\in\widetilde{H}).
\]
Thus, $\psi$ induces a permutation $\psi_K$ of $V(K)$
given by
\[
\psi_K(xN)=\psi(x)N.
\]
In particular, $\psi_K(N)=\omega N$.

Let $C,C'\in V(K)$. Then
\begin{align*}
\{C,C'\}\in E(K)
&\iff \text{there exist } x\in C,\ x'\in C'
\text{ such that } \{x,x'\}\in E(\widetilde{G})\\
&\iff \text{there exist } y\in\psi(C),\ y'\in\psi(C')
\text{ such that } \{y,y'\}\in E(\widetilde{G})\\
&\iff \{\psi_K(C),\psi_K(C')\}\in E(K),
\end{align*}
where the second equivalence follows from the fact that
$\psi$ is an automorphism of $\widetilde{G}$.
Thus, $\psi_K$ is an automorphism of $K$.
\end{proof}

\begin{claim}
$K$ is homomorphic to $H$.
\end{claim}

\begin{proof}
Since $N\subseteq\ker\rho$, the map $f:K\to H$ given by
$f(\omega N)=\rho(\omega)$ is well-defined.
Let $\{C,C'\}\in E(K)$, and choose $x\in C$ and $x'\in C'$
such that $\{x,x'\}\in E(\widetilde{G})$.
Since $\rho$ is a graph homomorphism, we have
\[
\{f(C),f(C')\}=\{\rho(x),\rho(x')\}\in E(H).
\]
\end{proof}

\begin{claim}
$G$ is homomorphic to $K$.
\end{claim}

\begin{proof}
By the definition of $E(K)$, the natural projection
$x\mapsto xN$ is a graph homomorphism from
$\widetilde{G}$ to $K$. Since $G$ is isomorphic
to the subgraph $\widetilde{G}\cap H_{e_H}$ of
$\widetilde{G}$, it follows that $G\to K$.
\end{proof}

It remains to show that $H\nrightarrow K$. Suppose that
$H\to K$. Then $H_0\to K$, and since $K$ is
vertex-transitive, we may choose a graph homomorphism
$\varphi:H_0\to K$ such that $N$ belongs to its image.

Denote by $K'$ the subgraph of $K$ induced by
$\varphi(V(H_0))$. We shall show that $K'$ is homomorphic
to $\widetilde{G}$. Consequently, $H_0\to\widetilde{G}$,
which, as we shall see, leads to a contradiction.

Let $x_0\in V(H_0)$ be such that $\varphi(x_0)=N$.
We first show that every coset $C\in V(K')$ contains
a representative of length at most $d$.

Indeed, let $x\in V(H_0)$ be such that $\varphi(x)=C$,
and let $x_0,x_1,\ldots,x_k=x$ be a shortest path
in $H_0$ from $x_0$ to $x$. Then $k\leq d$.
For each $1\leq i\leq k$, since $\varphi(x_{i-1})$
and $\varphi(x_i)$ are adjacent in $K$, there exist
adjacent vertices $u_i,v_i$ of $\widetilde{G}$ such that
\[
\varphi(x_{i-1})=u_iN,\qquad \varphi(x_i)=v_iN.
\]
Putting $t_i=u_i^{-1}v_i\in\widetilde{S}$, we obtain
\[
\varphi(x_i)=v_iN=(u_iN)(t_iN)
=\varphi(x_{i-1})(t_iN).
\]
Since $\varphi(x_0)=N$, it follows that
\[
C=\varphi(x)=(t_1\cdots t_k)N.
\]
Thus, $t_1\cdots t_k$ is a representative of $C$
of length at most $k\leq d$.

For each $C\in V(K')$, choose a representative
$\omega_C\in C$ of length at most $d$, and define
$f:K'\to\widetilde{G}$ by $f(C)=\omega_C$.
Let us show that $f$ is a graph homomorphism.

For every $n\in N$, left multiplication
by $n$ is an automorphism of $\widetilde{G}$. Indeed,
since $N\subseteq\ker\rho$, we have
$\varphi_n\circ\pi_{\rho(n)^{-1}}=\varphi_n$.

Let $\{C,C'\}\in E(K')$. By the definition of $E(K)$,
there exist adjacent vertices $u,v$ of $\widetilde{G}$
such that $u\in C$ and $v\in C'$.
Since $N$ is normal and $u,\omega_C\in C$, there exists
$n\in N$ such that $nu=\omega_C$.
Thus, $\omega_C$ and $nv$ are adjacent in $\widetilde{G}$,
and hence
\[
|nv|\leq|\omega_C|+1\leq d+1.
\]
Now, $\omega_{C'}$ is the unique representative of $C'$
of length at most $d+1$. Indeed, if $w\in C'$ and
$|w|\leq d+1$, then $\omega_{C'}^{-1}w\in N$ and
\[
|\omega_{C'}^{-1}w|
\leq|\omega_{C'}|+|w|\leq 2d+1.
\]
Hence, $\omega_{C'}^{-1}w=\varepsilon$.
Since $nv\in Nv=vN=C'$ and $|nv|\leq d+1$,
we conclude that $nv=\omega_{C'}$.
Thus, $f$ is a graph homomorphism, as desired.

Consequently, $H\to K$ implies $H_0\to\widetilde{G}$.

\pagebreak

\begin{claim}
$H\nrightarrow K$.
\end{claim}

\begin{proof}
Suppose, to the contrary, that $H\to K$. By the preceding
argument, there exists a graph homomorphism
$\psi:H_0\to\widetilde{G}$.
Since $\widetilde{G}\to H\to H_0$ and $H_0$ is a core,
$\psi$ is one-to-one.

We claim that the image of $\psi$ is contained in a single
block of $\widetilde{H}$. Otherwise, since $H_0$ is
connected, there exist two adjacent edges $\{a,b\}$
and $\{b,c\}$ of $H_0$ whose images lie in different
blocks of $\widetilde{H}$. Putting $\omega=\psi(b)$,
we have
\[
\psi(a)\in\omega H_\alpha,\qquad
\psi(c)\in\omega H_\beta
\]
for some distinct $\alpha,\beta\in H$.

Since $H_0$ is finite, connected and vertex-transitive,
it has no cut vertex. Indeed, otherwise every vertex
would be a cut vertex, whereas any leaf of a spanning
tree of $H_0$ is not a cut vertex.
Thus, there exists a path in $H_0$ connecting $a$ to $c$
and avoiding $b$. Since $\psi$ is one-to-one, the image
of this path is a path in $\widetilde{H}$ connecting
$\psi(a)$ to $\psi(c)$ and avoiding $\omega$,
contrary to Proposition~\ref{vertex deletion proposition}.

Hence, the image of $\psi$ is contained in a single
block $\omega H_\alpha$ of $\widetilde{H}$.
Since $\widetilde{G}\cap\omega H_\alpha$ is isomorphic
to $G$, it follows that $H_0\to G$, and therefore
$H\to G$, contrary to our assumption.
\end{proof}


\section{Discussion}

\begin{remark}

Theorem \ref{our density theorem} fails if we drop the assumption that $H$ is finite. In fact, the following holds: 

\begin{claim}

Let $G=(V,E)$ be a graph. Assume: 

\begin{enumerate}

\item $G$ is finite, 

\item $G$ is a core, 

\item $G$ is \textbf{not} vertex-transitive. 

\end{enumerate}
(These assumptions imply that $G$ is not homomorphically equivalent to any (finite or infinite) vertex-transitive graph.)
Then there exists an infinite vertex-transitive graph $H$ such that $G\rightarrowtail H$, but every (finite or infinite) vertex-transitive graph $K$ such that $G\rightarrow K$ satisfies $H\rightarrow K$ as well.
\end{claim}

Indeed, let $\mathcal{F}=\mathcal{F}(V)$ be the free group on the set
$V$. For each $v\in V$, we also write $v$ for the corresponding free
generator of $\mathcal{F}$. Define
\[
S=\{x^{-1}y\in\mathcal{F}\mid x,y\in V,\ \{x,y\}\in E\},
\]
Then $S=S^{-1}$ and $1_{\mathcal{F}}\notin S$. Set
$H=\operatorname{Cay}(\mathcal{F},S)$. It follows that $G\to H$. Moreover,
$H\nrightarrow G$, since $G$ is a finite core that is not
vertex-transitive, whereas $H$ is vertex-transitive.

Now let $K$ be vertex-transitive and suppose $G\to K$. Choose a Cayley
graph $\operatorname{Cay}(\Gamma,T)$ homomorphically equivalent to $K$.
Let $\varphi:G\to\operatorname{Cay}(\Gamma,T)$ be a homomorphism. By the
universal property of the free group, the map $v\mapsto\varphi(v)$ from
$V$ to $\Gamma$ extends to a group homomorphism
$\psi:\mathcal{F}\to\Gamma$. For every $x^{-1}y\in S$, we have
\[
\psi(x^{-1}y)=\varphi(x)^{-1}\varphi(y)\in T.
\]
Hence $\psi(S)\subseteq T$. If $a,b\in
V(H)=\mathcal{F}$ are adjacent in $H$, then $b=as$ for some $s\in S$.
Therefore
\[
\psi(b)=\psi(a)\psi(s),\qquad \psi(s)\in T,
\]
so $\psi(a)$ and $\psi(b)$ are adjacent in $\operatorname{Cay}(\Gamma,T)$.
Thus $\psi$ is a graph homomorphism from $H$ to
$\operatorname{Cay}(\Gamma,T)$. 
\end{remark}


\bibliographystyle{plain}
\bibliography{references}

\end{document}